\documentclass[11pt,a4paper,reqno]{article}

\usepackage[a4paper, margin=2.5cm]{geometry}

\usepackage{amssymb}
\usepackage{amsmath}
\usepackage{amsthm}
\usepackage{amsfonts}
\usepackage{hyperref}

\begin{document}

\theoremstyle{plain}
\newtheorem{theorem}{Theorem}
\newtheorem{corollary}[theorem]{Corollary}
\newtheorem{lemma}{Lemma}
\newtheorem{proposition}[theorem]{Proposition}

\theoremstyle{definition}
\newtheorem{definition}[theorem]{Definition}
\newtheorem{example}[theorem]{Example}
\newtheorem{conjecture}[theorem]{Conjecture}

\theoremstyle{remark}
\newtheorem{remark}{Remark}

\numberwithin{equation}{section}

\begin{center}
\vskip 0.5cm
{\LARGE\textbf{Fibonacci--Lucas Sums with Binomial Ratios}}
\vskip 0.6cm
{\large
Kunle Adegoke,\quad Adenike Olatinwo \\[0.1cm]
\small Department of Physics and Engineering Physics\\
Obafemi Awolowo University, Ile-Ife, Nigeria\\
\href{mailto:adegoke00@gmail.com}{\texttt{adegoke00@gmail.com}}\quad
\href{mailto:aolatinwo@oauife.edu.ng}{\texttt{aolatinwo@oauife.edu.ng}}\\[0.3cm]
\large Tokunbo Omiyinka\\[0.1cm]
\small Department of Mathematical and Physical Sciences\\
Concordia University of Edmonton\\
and Faculty of Education, University of Alberta, Edmonton, Alberta, Canada\\
\href{mailto:omiyinka@ualberta.ca}{\texttt{omiyinka@ualberta.ca}}
}
\end{center}

\vskip 0.4cm

\begin{abstract}
We study sums of products of powers of Fibonacci and Lucas numbers weighted by the binomial ratio $\binom{n}{k}\binom{k+m}{m}^{-1}$, where $m$ and $n$ are non-negative integers. A split form of the binomial theorem, combined with the Binet formulas, gives a single formula for $F_k^rL_k^s$ with arbitrary non-negative integers $r$ and $s$. We record explicit evaluations for several small powers, including cubic and quartic cases, and extend the general formula to Lucas sequences. We also apply a known ratio-weighted binomial-transform identity, with applications to Bernoulli, Catalan, Fibonacci and Lucas numbers.
\end{abstract}



\section{Introduction}
The Fibonacci numbers, $F_j$, and the Lucas numbers, $L_j$, are defined for all $j\in\mathbb Z$ by the recurrence relations
\[
F_j = F_{j-1} + F_{j-2} \quad (j\ge 2), \qquad F_0 = 0,\; F_1 = 1;
\]
and
\[
L_j = L_{j-1} + L_{j-2} \quad (j\ge 2), \qquad L_0 = 2,\; L_1 = 1;
\]
with negative-index extensions
\[
F_{-j} = (-1)^{j-1}F_j, \qquad L_{-j} = (-1)^j L_j.
\]
Throughout this paper, we denote the golden ratio by $\alpha = (1+\sqrt{5})/2$ and its conjugate by $\beta = (1-\sqrt{5})/2 = -1/\alpha$, so that $\alpha+\beta=1$, $\alpha-\beta=\sqrt{5}$, and $\alpha\beta=-1$. Moreover, $\alpha^2 = \alpha+1$ and $\beta^2 = \beta+1$.

The Binet formulas for the Fibonacci and Lucas numbers are
\begin{equation}\label{eq.binet}
F_j = \frac{\alpha^j - \beta^j}{\alpha - \beta}, \qquad L_j = \alpha^j + \beta^j, \qquad j\in\mathbb Z.
\end{equation}
Comprehensive treatments of these sequences may be found in Koshy~\cite{koshy} and Vajda~\cite{vajda}.

Binomial identities involving Fibonacci and Lucas numbers have long attracted attention; see, for example, Carlitz~\cite{carlitz78}, Dresel~\cite{dresel93}, Hoggatt and Bicknell~\cite{hoggatt64a,hoggatt64b}, Layman~\cite{layman77}, Long~\cite{long90}, and Wessner~\cite{wessner66}. The purpose of this paper is to derive a unified collection of identities involving Fibonacci and Lucas numbers weighted by the binomial ratio $\binom{n}{k}\binom{k+m}{m}^{-1}$. Closely related sums with the weights $1/(k+1)$, $1/(k+2)$, and $1/((k+1)(k+2))$ were studied by Frontczak~\cite{frontczak24}. Related linear and higher-power binomial Fibonacci--Lucas sums are studied in~\cite{afg22}; in contrast, the present work systematically incorporates the ratio weight $\binom{n}{k}\binom{k+m}{m}^{-1}$ for general $m$ (including explicit cubic and quartic evaluations) and applies a known ratio-weighted binomial-transform identity~\cite{chen07,adegoke25}. Several special cases are known: binomial sums of powers at $m=0$ are treated in~\cite{adegoke21}, and square and fourth-power sums at $m=n$ in~\cite{kilic10}. Our aim is to present a uniform treatment of products $F_k^rL_k^s$ with two free parameters $m$ and $n$. Our entire development rests on the following elementary combinatorial lemma.

\begin{lemma}\label{lem.main}
If $m$ and $n$ are non-negative integers and $x$ is a complex variable (adopting the convention $0^0=1$), then
\begin{equation}\label{main}
\sum_{k=0}^{n} \binom{n}{k}\binom{k+m}{m}^{-1} x^{m+k}
= \binom{n+m}{m}^{-1}(1+x)^{m+n} - \sum_{k=1}^{m} \binom{m}{k}\binom{k+n}{n}^{-1} x^{m-k}.
\end{equation}
\end{lemma}

\begin{proof}
Observe the factorial identities
\begin{equation*}
\binom{n+m}{m}\binom{n}{k}\binom{k+m}{m}^{-1}
= \frac{(n+m)!}{m!\,n!}\cdot\frac{n!}{k!\,(n-k)!}\cdot\frac{m!\,k!}{(k+m)!}
= \binom{m+n}{m+k}
\end{equation*}
and
\[
\binom{n+m}{m}\binom{m}{k}\binom{k+n}{n}^{-1}
= \frac{(n+m)!}{m!\,n!}\cdot\frac{m!}{k!\,(m-k)!}\cdot\frac{n!\,k!}{(k+n)!}
= \binom{m+n}{m-k}.
\]
Multiplying~\eqref{main} through by $\binom{n+m}{m}$ therefore transforms it into
\[
\sum_{k=0}^{n}\binom{m+n}{m+k} x^{m+k}
= (1+x)^{m+n} - \sum_{k=1}^{m}\binom{m+n}{m-k} x^{m-k}.
\]
Setting $j=m+k$ on the left-hand side and $j=m-k$ in the sum on the right-hand side yields
\[
\sum_{j=m}^{m+n}\binom{m+n}{j}x^j + \sum_{j=0}^{m-1}\binom{m+n}{j}x^j = (1+x)^{m+n},
\]
which holds identically by the binomial theorem (with the empty sum interpreted as $0$ when $m=0$).
\end{proof}

\begin{remark}
Lemma~2.1 of Kili\c{c} and Ionascu~\cite{kilic10} is the special case $m=n$ of~\eqref{main}, since
\[
\binom{2n}{k+n} = \binom{n}{k}\binom{2n}{n}\binom{k+n}{n}^{-1}.
\]
Compare also~\eqref{main} with Gould~\cite[Identity~(4.15)]{gould}.
\end{remark}

\section{Main Results}\label{sec.main}

For non-negative integers $r$ and $s$, put $d=r+s$ and define the integers $c_t=c_t(r,s)$ and the numbers $\lambda_t$ by
\[
(1-z)^r(1+z)^s=\sum_{t=0}^{d}c_tz^t,
\qquad
\lambda_t=\alpha^{d-t}\beta^{t}\qquad(0\le t\le d).
\]
\begin{theorem}\label{thm.general_powers}
Let $m,n,r,s$ be non-negative integers, and let $x\in\mathbb C\setminus\{0\}$. Fixing the positive square root $\sqrt{5}=\alpha-\beta$ in $5^{-r/2}$, we have
\begin{align}\label{eq.general_powers}
\sum_{k=0}^{n}\binom{n}{k}\binom{k+m}{m}^{-1}F_k^rL_k^sx^k
&=\frac{x^{-m}}{5^{r/2}}\binom{m+n}{n}^{-1}\sum_{t=0}^{d}c_t\lambda_t^{-m}(1+\lambda_tx)^{m+n}\nonumber\\
&\qquad-(-1)^r\sum_{k=1}^{m}(-1)^{dk}\binom{m}{k}\binom{k+n}{n}^{-1}F_k^rL_k^sx^{-k}.
\end{align}
\end{theorem}

\begin{proof}
By the Binet formulas and the binomial theorem, for every integer $k$,
\begin{equation}\label{eq.power_expansion}
F_k^rL_k^s=5^{-r/2}(\alpha^k-\beta^k)^r(\alpha^k+\beta^k)^s=5^{-r/2}\sum_{t=0}^{d}c_t\lambda_t^k.
\end{equation}
Divide~\eqref{main} by $x^m$ and replace $x$ by $\lambda_tx$ to obtain
\[
\sum_{k=0}^{n}\binom{n}{k}\binom{k+m}{m}^{-1}(\lambda_tx)^k
=\binom{m+n}{n}^{-1}(\lambda_tx)^{-m}(1+\lambda_tx)^{m+n}
-\sum_{k=1}^{m}\binom{m}{k}\binom{k+n}{n}^{-1}(\lambda_tx)^{-k}.
\]
Multiply by $5^{-r/2}c_t$ and sum over $t$. The left-hand side follows from~\eqref{eq.power_expansion}. For the last sum, note that $\alpha\beta=-1$ gives $\lambda_t^{-1}=(-1)^d\lambda_{d-t}$, while replacing $z$ by $1/z$ in the generating polynomial $(1-z)^r(1+z)^s$ gives $c_{d-t}=(-1)^rc_t$. Re-indexing $u=d-t$ yields
\[
5^{-r/2}\sum_{t=0}^{d}c_t\lambda_t^{-k}
=5^{-r/2}\sum_{t=0}^{d}c_t(-1)^{dk}\lambda_{d-t}^{k}
=(-1)^{r+dk}\,5^{-r/2}\sum_{u=0}^{d}c_u\lambda_u^{k}
=(-1)^{r+dk}F_k^rL_k^s,
\]
which completes the proof.
\end{proof}

\begin{remark}
The cases with $1\le d\le 4$ correspond to the following coefficients.
\begin{center}
\begin{tabular}{ll@{\qquad}ll}
\hline
Summand & $(c_0,\dots,c_d)$ & Summand & $(c_0,\dots,c_d)$\\
\hline
$F_k$ & $(1,-1)$ & $L_k$ & $(1,1)$\\
$F_k^2$ & $(1,-2,1)$ & $L_k^2$ & $(1,2,1)$\\
$F_kL_k=F_{2k}$ & $(1,0,-1)$ & $F_k^3$ & $(1,-3,3,-1)$\\
$F_k^2L_k$ & $(1,-1,-1,1)$ & $F_kL_k^2$ & $(1,1,-1,-1)$\\
$L_k^3$ & $(1,3,3,1)$ & $F_k^4$ & $(1,-4,6,-4,1)$\\
$F_k^3L_k$ & $(1,-2,0,2,-1)$ & $F_k^2L_k^2=F_{2k}^2$ & $(1,0,-2,0,1)$\\
$F_kL_k^3$ & $(1,2,0,-2,-1)$ & $L_k^4$ & $(1,4,6,4,1)$\\
\hline
\end{tabular}
\end{center}
\end{remark}

\begin{remark}
A similar result to Theorem~\ref{thm.general_powers} is proved in~\cite[Lemma 2.1]{adegoke21}.
\end{remark}

\section{Representative Special Cases}
In this section, we give explicit illustrations of Theorem~\ref{thm.general_powers} at $x=\pm1$ and in a few instances at $x=\pm1/2$.
\subsection{Fibonacci--Lucas Identities}\label{sec.rational}

\begin{proposition}\label{prop.one}
If $m$ and $n$ are non-negative integers, then
\begin{equation}\label{d20ic5u}
\sum_{k=0}^{n} \binom{n}{k}\binom{k+m}{m}^{-1} F_k
= \binom{n+m}{m}^{-1} F_{m+2n} + \sum_{k=1}^{m} \binom{m}{k}\binom{k+n}{n}^{-1} (-1)^k F_k
\end{equation}
and
\begin{equation}\label{zg60q2d}
\sum_{k=0}^{n} \binom{n}{k}\binom{k+m}{m}^{-1} L_k
= \binom{n+m}{m}^{-1} L_{m+2n} - \sum_{k=1}^{m} \binom{m}{k}\binom{k+n}{n}^{-1} (-1)^k L_k.
\end{equation}
\end{proposition}
\begin{proof}
Take $x=1$ in Theorem~\ref{thm.general_powers} with $(r,s)=(1,0)$ and $(0,1)$, and use $1+\alpha=\alpha^2$, $1+\beta=\beta^2$.
\end{proof}

In particular, at $m=0$ we recover the classical identities
\[
\sum_{k=0}^{n}\binom{n}{k}F_k = F_{2n}, \qquad \sum_{k=0}^{n}\binom{n}{k}L_k = L_{2n},
\]
while at $m=1$ we obtain
\[
\sum_{k=0}^{n}\binom{n}{k}\frac{F_k}{k+1} = \frac{F_{2n+1}-1}{n+1}
= \frac{1}{n+1}\times
\begin{cases}
F_{n+1}L_n, & \text{if $n$ is odd;}\\
F_n L_{n+1}, & \text{if $n$ is even;}
\end{cases}
\]
and
\[
\sum_{k=0}^{n}\binom{n}{k}\frac{L_k}{k+1} = \frac{L_{2n+1}+1}{n+1}
= \frac{1}{n+1}\times
\begin{cases}
5F_{n+1}F_n, & \text{if $n$ is odd;}\\
L_{n+1}L_n, & \text{if $n$ is even.}
\end{cases}
\]

The case $m=1$ overlaps with identities in~\cite{frontczak24}.

Setting $n=0$ and $n=1$ in~\eqref{d20ic5u} and~\eqref{zg60q2d}, in turn, and re-labelling $m$ to $n$ we obtain
\[
\sum_{k=0}^{n}(-1)^k\binom{n}{k}F_k = -F_n, \qquad
\sum_{k=0}^{n}(-1)^k\binom{n}{k}L_k = L_n,
\]
and
\[
\sum_{k=0}^{n}(-1)^k\binom{n}{k}\frac{F_k}{k+1} = -\frac{F_{n+2}-1}{n+1}, \qquad
\sum_{k=0}^{n}(-1)^k\binom{n}{k}\frac{L_k}{k+1} = \frac{L_{n+2}-1}{n+1}.
\]

\begin{proposition}
If $m$ and $n$ are non-negative integers, then
\begin{align*}
\sum_{k=0}^{n} (-1)^k \binom{n}{k}\binom{k+m}{m}^{-1} 2^{-k} F_k
&= -2^{-n}\binom{n+m}{n}^{-1} F_{3m+2n} + \sum_{k=1}^{m} \binom{m}{k}\binom{k+n}{n}^{-1} 2^k F_k,\\
\sum_{k=0}^{n} (-1)^k \binom{n}{k}\binom{k+m}{m}^{-1} 2^{-k} L_k
&= 2^{-n}\binom{n+m}{n}^{-1} L_{3m+2n} - \sum_{k=1}^{m} \binom{m}{k}\binom{k+n}{n}^{-1} 2^k L_k.
\end{align*}
\end{proposition}
\begin{proof}
Take $x=-1/2$ in Theorem~\ref{thm.general_powers} with $d=1$, and use $1-\alpha/2=\beta^2/2$, $1-\beta/2=\alpha^2/2$.
\end{proof}

\begin{proposition}
If $m$ and $n$ are non-negative integers, then
\begin{align*}
\sum_{k=0}^{n} \binom{n}{k}\binom{k+m}{m}^{-1} 2^k F_k
&= 2^{-m}\binom{n+m}{n}^{-1} F_{2m+3n} + \sum_{k=1}^{m} (-1)^k \binom{m}{k}\binom{k+n}{n}^{-1} 2^{-k} F_k,\\
\sum_{k=0}^{n} \binom{n}{k}\binom{k+m}{m}^{-1} 2^k L_k
&= 2^{-m}\binom{n+m}{n}^{-1} L_{2m+3n} - \sum_{k=1}^{m} (-1)^k \binom{m}{k}\binom{k+n}{n}^{-1} 2^{-k} L_k.
\end{align*}
\end{proposition}
\begin{proof}
Take $x=2$ in Theorem~\ref{thm.general_powers} with $d=1$, and use $1+2\alpha=\alpha^3$, $1+2\beta=\beta^3$.
\end{proof}

\begin{proposition}\label{prop.half}
Let $m$ and $n$ be non-negative integers. Then
\begin{align*}
\sum_{k=0}^{n} 2^{-k} \binom{n}{k}\binom{k+m}{m}^{-1} F_k
&= \sum_{k=1}^{m} (-1)^k 2^k \binom{m}{k}\binom{k+n}{n}^{-1} F_k\\
&\quad + \begin{cases}
5^{(m+n)/2}\, 2^{-n} \binom{n+m}{n}^{-1} F_n, & \text{if $m+n$ is even;}\\
5^{(m+n-1)/2}\, 2^{-n} \binom{n+m}{n}^{-1} L_n, & \text{if $m+n$ is odd;}
\end{cases}
\end{align*}
and
\begin{align*}
\sum_{k=0}^{n} 2^{-k} \binom{n}{k}\binom{k+m}{m}^{-1} L_k
&= -\sum_{k=1}^{m} (-1)^k 2^k \binom{m}{k}\binom{k+n}{n}^{-1} L_k\\
&\quad + \begin{cases}
5^{(m+n)/2}\, 2^{-n} \binom{n+m}{n}^{-1} L_n, & \text{if $m+n$ is even;}\\
5^{(m+n+1)/2}\, 2^{-n} \binom{n+m}{n}^{-1} F_n, & \text{if $m+n$ is odd.}
\end{cases}
\end{align*}
\end{proposition}
\begin{proof}
Take $x=1/2$ in Theorem~\ref{thm.general_powers} with $d=1$, use $1+\alpha/2=\sqrt5\,\alpha/2$, $1+\beta/2=-\sqrt5\,\beta/2$, and separate the parities of $m+n$.
\end{proof}

\begin{remark}
Equivalently, Proposition~\ref{prop.half} can be stated by separating the parity cases directly: if $m$ and $n$ have the same parity, then
\begin{align*}
\sum_{k=0}^{n} 2^{-k} \binom{n}{k}\binom{k+m}{m}^{-1} F_k
&= \sum_{k=1}^{m} (-1)^k 2^k \binom{m}{k}\binom{k+n}{n}^{-1} F_k
+ 5^{(m+n)/2}\, 2^{-n} \binom{n+m}{n}^{-1} F_n,\\
\sum_{k=0}^{n} 2^{-k} \binom{n}{k}\binom{k+m}{m}^{-1} L_k
&= -\sum_{k=1}^{m} (-1)^k 2^k \binom{m}{k}\binom{k+n}{n}^{-1} L_k
+ 5^{(m+n)/2}\, 2^{-n} \binom{n+m}{n}^{-1} L_n;
\end{align*}
whereas if $m$ and $n$ have opposite parity, then
\begin{align*}
\sum_{k=0}^{n} 2^{-k} \binom{n}{k}\binom{k+m}{m}^{-1} F_k
&= \sum_{k=1}^{m} (-1)^k 2^k \binom{m}{k}\binom{k+n}{n}^{-1} F_k
+ 5^{(m+n-1)/2}\, 2^{-n} \binom{n+m}{n}^{-1} L_n,\\
\sum_{k=0}^{n} 2^{-k} \binom{n}{k}\binom{k+m}{m}^{-1} L_k
&= -\sum_{k=1}^{m} (-1)^k 2^k \binom{m}{k}\binom{k+n}{n}^{-1} L_k
+ 5^{(m+n+1)/2}\, 2^{-n} \binom{n+m}{n}^{-1} F_n.
\end{align*}
\end{remark}

\begin{example}
Setting $m=1$ in Proposition~\ref{prop.half} yields closed-form evaluations for all non-negative integers $n$ according to parity:
\begin{enumerate}
\item \emph{For $n$ even (opposite parity, $m+n=n+1$ odd):}
\[
\sum_{k=0}^{n} \frac{2^{-k}}{k+1}\binom{n}{k} F_k
= -\frac{2}{n+1} + \frac{5^{n/2}\,2^{-n}}{n+1}\,L_n
\]
and
\[
\sum_{k=0}^{n} \frac{2^{-k}}{k+1}\binom{n}{k} L_k
= \frac{2}{n+1} + \frac{5^{(n+2)/2}\,2^{-n}}{n+1}\,F_n.
\]

\item \emph{For $n$ odd (same parity, $m+n=n+1$ even):}
\[
\sum_{k=0}^{n} \frac{2^{-k}}{k+1}\binom{n}{k} F_k
= -\frac{2}{n+1} + \frac{5^{(n+1)/2}\,2^{-n}}{n+1}\,F_n
\]
and
\[
\sum_{k=0}^{n} \frac{2^{-k}}{k+1}\binom{n}{k} L_k
= \frac{2}{n+1} + \frac{5^{(n+1)/2}\,2^{-n}}{n+1}\,L_n.
\]
\end{enumerate}
\end{example}

\subsection{Quadratic and Double-Index Identities}

The diagonal ($m=n$) formulas in the next proposition were obtained by Kili\c{c} and Ionascu~\cite{kilic10}.

\begin{proposition}\label{prop.FLsq_x1_parity}
Let $m$ and $n$ be non-negative integers with $m+n\ge 1$. Then
\begin{align}\label{eq.Fsq_x1_parity}
\sum_{k=0}^{n}\binom{n}{k}\binom{k+m}{m}^{-1} F_k^2
&= \binom{m+n}{n}^{-1}\times
\begin{cases}
5^{(m+n-2)/2} L_{m-n}, & \text{if $m+n$ is even;}\\[4pt]
5^{(m+n-1)/2} F_{m-n}, & \text{if $m+n$ is odd,}
\end{cases}\nonumber\\
&\qquad\qquad - \sum_{k=1}^{m}\binom{m}{k}\binom{k+n}{n}^{-1} F_k^2
\end{align}
and
\begin{align}\label{eq.Lsq_x1_parity}
\sum_{k=0}^{n}\binom{n}{k}\binom{k+m}{m}^{-1} L_k^2
&= \binom{m+n}{n}^{-1}\times
\begin{cases}
5^{(m+n)/2} L_{m-n}, & \text{if $m+n$ is even;}\\[4pt]
5^{(m+n+1)/2} F_{m-n}, & \text{if $m+n$ is odd,}
\end{cases}\nonumber\\
&\qquad\qquad - \sum_{k=1}^{m}\binom{m}{k}\binom{k+n}{n}^{-1} L_k^2.
\end{align}
In particular, for any positive integer $n$,
\[
\sum_{k=0}^{n}\binom{n}{k}\binom{k+n}{n}^{-1} F_k^2 = \binom{2n}{n}^{-1} 5^{n-1}
\]
and
\[
\sum_{k=0}^{n}\binom{n}{k}\binom{k+n}{n}^{-1} L_k^2 = \binom{2n}{n}^{-1} 5^n + 2.
\]
\end{proposition}

\begin{proof}
Take $x=1$ in Theorem~\ref{thm.general_powers} with $(r,s)=(2,0)$ and $(0,2)$, where $(\lambda_0,\lambda_1,\lambda_2)=(\alpha^2,-1,\beta^2)$. The middle term vanishes since $m+n\ge1$. Use $1+\alpha^2=\sqrt5\,\alpha$, $1+\beta^2=-\sqrt5\,\beta$ and separate the parities of $m+n$. The diagonal formulas follow by setting $m=n$ and solving for the left-hand side.
\end{proof}

\begin{remark}
Classical binomial-Fibonacci and binomial-Lucas square sums of the type studied by Carlitz~\cite{carlitz78} and Layman~\cite{layman77} are typically one-parameter identities indexed only by $n$. Setting $m=0$ in Proposition~\ref{prop.FLsq_x1_parity} recovers these one-parameter boundary cases for $n\ge 1$ (with the empty sum on the right equal to $0$):
\[
\sum_{k=0}^{n}\binom{n}{k} F_k^2 =
\begin{cases}
5^{(n-2)/2} L_n, & \text{if $n$ is even;}\\
5^{(n-1)/2} F_n, & \text{if $n$ is odd;}
\end{cases}
\qquad
\sum_{k=0}^{n}\binom{n}{k} L_k^2 =
\begin{cases}
5^{n/2} L_n, & \text{if $n$ is even;}\\
5^{(n+1)/2} F_n, & \text{if $n$ is odd.}
\end{cases}
\]
At the other extreme, setting $m=n\ge 1$ (same parity, with $L_0=2$, $F_0=0$, and $L_0^2=4$) immediately recovers the diagonal formulas stated in the proposition. Thus, introducing the second parameter $m$ via the binomial ratio $\binom{k+m}{m}^{-1}$ generalizes both the classical one-parameter sums and the central symmetric case within a single two-parameter identity.
\end{remark}

\begin{proposition}\label{prop.FLsq_xm1}
Let $m$ and $n$ be non-negative integers. Then
\begin{align}\label{eq.Fsq_xm1}
\sum_{k=0}^{n}(-1)^k\binom{n}{k}\binom{k+m}{m}^{-1} F_k^2
&= \frac{1}{5}\binom{m+n}{n}^{-1}\Bigl((-1)^m L_{m-n} - 2^{m+n+1}\Bigr)\nonumber\\
&\qquad - \sum_{k=1}^{m}(-1)^k\binom{m}{k}\binom{k+n}{n}^{-1} F_k^2
\end{align}
and
\begin{align}\label{eq.Lsq_xm1}
\sum_{k=0}^{n}(-1)^k\binom{n}{k}\binom{k+m}{m}^{-1} L_k^2
&= \binom{m+n}{n}^{-1}\Bigl((-1)^m L_{m-n} + 2^{m+n+1}\Bigr)\nonumber\\
&\qquad - \sum_{k=1}^{m}(-1)^k\binom{m}{k}\binom{k+n}{n}^{-1} L_k^2.
\end{align}
\end{proposition}

\begin{proof}
Take $x=-1$ in Theorem~\ref{thm.general_powers} with $(r,s)=(2,0)$ and $(0,2)$, and use $1-\alpha^2=-\alpha$, $1-\beta^2=-\beta$. The middle term contributes $c_1 2^{m+n}$.
\end{proof}

\begin{corollary}\label{cor.FLsq_m1}
Let $n$ be a non-negative integer. Then
\begin{equation}\label{eq.Fsq_m1_x1}
\sum_{k=0}^{n}\frac{1}{k+1}\binom{n}{k} F_k^2
= \frac{1}{n+1}\times
\begin{cases}
5^{(n-1)/2} L_{n-1} - 1, & \text{if $n$ is odd;}\\[4pt]
5^{n/2} F_{n-1} - 1, & \text{if $n$ is even,}
\end{cases}
\end{equation}
\begin{equation}\label{eq.Lsq_m1_x1}
\sum_{k=0}^{n}\frac{1}{k+1}\binom{n}{k} L_k^2
= \frac{1}{n+1}\times
\begin{cases}
5^{(n+1)/2} L_{n-1} - 1, & \text{if $n$ is odd;}\\[4pt]
5^{(n+2)/2} F_{n-1} - 1, & \text{if $n$ is even,}
\end{cases}
\end{equation}
\begin{equation}\label{eq.Fsq_m1_xm1}
\sum_{k=0}^{n}\frac{(-1)^k}{k+1}\binom{n}{k} F_k^2
= \frac{5 - L_{1-n} - 2^{n+2}}{5(n+1)},
\end{equation}
and
\begin{equation}\label{eq.Lsq_m1_xm1}
\sum_{k=0}^{n}\frac{(-1)^k}{k+1}\binom{n}{k} L_k^2
= \frac{1 - L_{1-n} + 2^{n+2}}{n+1}.
\end{equation}
\end{corollary}

\begin{proof}
Set $m=1$ in Proposition~\ref{prop.FLsq_x1_parity} and Proposition~\ref{prop.FLsq_xm1}. Since $\binom{k+1}{1}=k+1$, $\binom{n+1}{n}=n+1$, and $F_1^2=L_1^2=1$, the finite sum $\sum_{k=1}^{m}$ reduces to $\frac{1}{n+1}$ (for $x=1$) and $-\frac{1}{n+1}$ (for $x=-1$). In~\eqref{eq.Fsq_x1_parity} and~\eqref{eq.Lsq_x1_parity}, $m$ and $n$ have the same parity when $n$ is odd and opposite parity when $n$ is even; using $L_{1-n}=L_{n-1}$ (for $n$ odd) and $F_{1-n}=F_{n-1}$ (for $n$ even) gives~\eqref{eq.Fsq_m1_x1} and~\eqref{eq.Lsq_m1_x1}. Setting $m=1$ in~\eqref{eq.Fsq_xm1} and~\eqref{eq.Lsq_xm1} directly yields~\eqref{eq.Fsq_m1_xm1} and~\eqref{eq.Lsq_m1_xm1}.
\end{proof}

\begin{proposition}\label{prop.F2k_x1_xm1}
Let $m$ and $n$ be non-negative integers. Then, at $x=1$ (for $m+n\ge 1$),
\begin{align}\label{eq.F2k_x1_parity}
\sum_{k=0}^{n}\binom{n}{k}\binom{k+m}{m}^{-1} F_{2k}
&= \binom{m+n}{n}^{-1}\times
\begin{cases}
5^{(m+n)/2} F_{n-m}, & \text{if $m+n$ is even;}\\[4pt]
5^{(m+n-1)/2} L_{n-m}, & \text{if $m+n$ is odd,}
\end{cases}\nonumber\\
&\qquad\qquad + \sum_{k=1}^{m}\binom{m}{k}\binom{k+n}{n}^{-1} F_{2k},
\end{align}
and, at $x=-1$,
\begin{equation}\label{eq.F2k_xm1}
\sum_{k=0}^{n}(-1)^k\binom{n}{k}\binom{k+m}{m}^{-1} F_{2k}
= \binom{m+n}{n}^{-1}(-1)^n F_{n-m}
+ \sum_{k=1}^{m}(-1)^k\binom{m}{k}\binom{k+n}{n}^{-1} F_{2k}.
\end{equation}
\end{proposition}

\begin{proof}
Since $F_{2k}=F_kL_k$, take $(r,s)=(1,1)$ in Theorem~\ref{thm.general_powers}, so $c_1=0$. At $x=1$ use $1+\alpha^2=\sqrt5\,\alpha$ and $1+\beta^2=-\sqrt5\,\beta$; at $x=-1$ use $1-\alpha^2=-\alpha$ and $1-\beta^2=-\beta$.
\end{proof}

\begin{corollary}\label{cor.F2k_m1}
Let $n$ be a non-negative integer. Then
\begin{equation}\label{eq.F2k_m1_x1}
\sum_{k=0}^{n}\frac{1}{k+1}\binom{n}{k} F_{2k}
= \frac{1}{n+1}\times
\begin{cases}
5^{(n+1)/2} F_{n-1} + 1, & \text{if $n$ is odd;}\\[4pt]
5^{n/2} L_{n-1} + 1, & \text{if $n$ is even,}
\end{cases}
\end{equation}
and
\begin{equation}\label{eq.F2k_m1_xm1}
\sum_{k=0}^{n}\frac{(-1)^k}{k+1}\binom{n}{k} F_{2k}
= \frac{(-1)^n F_{n-1} - 1}{n+1}.
\end{equation}
\end{corollary}

\begin{proof}
Set $m=1$ in Proposition~\ref{prop.F2k_x1_xm1}. The correction term is $1/(n+1)$ at $x=1$ and $-1/(n+1)$ at $x=-1$. Finally, $F_{1-n}=(-1)^nF_{n-1}$ and $L_{1-n}=(-1)^{n-1}L_{n-1}$.
\end{proof}

\subsection{Cubic and Mixed Cubic Identities}

\begin{proposition}\label{prop.FLcube}
Let $m$ and $n$ be non-negative integers and put $N=m+n$. Then
\begin{equation}\label{eq.Fcube_x1}
\begin{split}
\sum_{k=0}^{n}\binom{n}{k}\binom{k+m}{m}^{-1}F_k^3
&=\frac{1}{5}\binom{m+n}{n}^{-1}\Bigl(2^{N}F_{2n-m}+3F_{2m+n}\Bigr)\\
&\quad +\sum_{k=1}^{m}(-1)^k\binom{m}{k}\binom{k+n}{n}^{-1}F_k^3
\end{split}
\end{equation}
and
\begin{equation}\label{eq.Lcube_x1}
\begin{split}
\sum_{k=0}^{n}\binom{n}{k}\binom{k+m}{m}^{-1}L_k^3
&=\binom{m+n}{n}^{-1}\Bigl(2^{N}L_{2n-m}+3L_{2m+n}\Bigr)\\
&\quad -\sum_{k=1}^{m}(-1)^k\binom{m}{k}\binom{k+n}{n}^{-1}L_k^3.
\end{split}
\end{equation}

\end{proposition}
\begin{proof}
Take $(r,s)=(3,0)$ and $(0,3)$ in Theorem~\ref{thm.general_powers}. Here $(\lambda_0,\lambda_1,\lambda_2,\lambda_3)=(\alpha^3,-\alpha,-\beta,\beta^3)$. Simplify using $1+\alpha^3=2\alpha^2$, $1-\alpha=\beta$, $1-\alpha^3=-2\alpha$, $1+\alpha=\alpha^2$, their conjugates, and~\eqref{eq.binet}.
\end{proof}

\begin{remark}
At $m=0$, the evaluations of $F_k^3$ and $L_k^3$ appear in~\cite{adegoke21}.
\end{remark}

\begin{proposition}\label{prop.FLmixedcube}
Let $m$ and $n$ be non-negative integers and put $N=m+n$. Then
\begin{equation}
\begin{split}
\sum_{k=0}^{n}\binom{n}{k}\binom{k+m}{m}^{-1}F_k^2L_k
&=\frac{1}{5}\binom{m+n}{n}^{-1}\Bigl(2^{N}L_{2n-m}-L_{2m+n}\Bigr)\\
&\quad -\sum_{k=1}^{m}(-1)^k\binom{m}{k}\binom{k+n}{n}^{-1}F_k^2L_k
\end{split}
\end{equation}
and
\begin{equation}
\begin{split}
\sum_{k=0}^{n}\binom{n}{k}\binom{k+m}{m}^{-1}F_kL_k^2
&=\binom{m+n}{n}^{-1}\Bigl(2^{N}F_{2n-m}-F_{2m+n}\Bigr)\\
&\quad +\sum_{k=1}^{m}(-1)^k\binom{m}{k}\binom{k+n}{n}^{-1}F_kL_k^2.
\end{split}
\end{equation}

\end{proposition}
\begin{proof}
Take $(r,s)=(2,1)$ and $(1,2)$ in Theorem~\ref{thm.general_powers}, with the same $\lambda_t$ and simplifications as in the proof of Proposition~\ref{prop.FLcube}.
\end{proof}

\begin{corollary}\label{cor.cubic_special}
For any non-negative integer $n$,
\begin{align*}
\sum_{\substack{k=0\\ k\ \mathrm{odd}}}^{n}\binom{n}{k}\binom{k+n}{n}^{-1} F_k^3
&= \frac{1}{10}\binom{2n}{n}^{-1}\bigl(4^n F_n + 3F_{3n}\bigr),\\
\sum_{\substack{k=0\\ k\ \mathrm{odd}}}^{n}\binom{n}{k}\binom{k+n}{n}^{-1} L_k^2 F_k
&= \frac{1}{2}\binom{2n}{n}^{-1}\bigl(4^n F_n - F_{3n}\bigr),\\
\sum_{\substack{k=0\\ k\ \mathrm{even}}}^{n}\binom{n}{k}\binom{k+n}{n}^{-1} F_k^2 L_k
&= \frac{1}{10}\binom{2n}{n}^{-1}\bigl(4^n L_n - L_{3n}\bigr),\\
\sum_{\substack{k=0\\ k\ \mathrm{even}}}^{n}\binom{n}{k}\binom{k+n}{n}^{-1} L_k^3
&= \frac{1}{2}\binom{2n}{n}^{-1}\bigl(4^n L_n + 3L_{3n}\bigr) + 4.
\end{align*}
\end{corollary}
\begin{proof}
Set $m=n$ in Propositions~\ref{prop.FLcube} and~\ref{prop.FLmixedcube} at $x=\pm1$. The $k=0$ term of each correction sum may be adjoined, since it vanishes for $F_k^3$, $F_kL_k^2$ and $F_k^2L_k$, and equals $8$ for $L_k^3$. Adding or subtracting the $x=1$ and $x=-1$ identities then isolates the terms of one parity.
\end{proof}

\subsection{Quartic and Mixed Quartic Identities}

\begin{proposition}\label{prop.quartic1}
Let $m$ and $n$ be non-negative integers and put $N=m+n$. Then
\begin{equation}
\begin{split}
\sum_{k=0}^{n}\binom{n}{k}\binom{k+m}{m}^{-1}F_k^4
&=\frac{1}{25}\binom{m+n}{n}^{-1}\Bigl(3^{N}L_{2n-2m}-4(-1)^nL_{n-m}+6\cdot 2^{N}\Bigr)\\
&\quad -\sum_{k=1}^{m}\binom{m}{k}\binom{k+n}{n}^{-1}F_k^4,
\end{split}
\end{equation}
\begin{equation}
\begin{split}
\sum_{k=0}^{n}\binom{n}{k}\binom{k+m}{m}^{-1}L_k^4
&=\binom{m+n}{n}^{-1}\Bigl(3^{N}L_{2n-2m}+4(-1)^nL_{n-m}+6\cdot 2^{N}\Bigr)\\
&\quad -\sum_{k=1}^{m}\binom{m}{k}\binom{k+n}{n}^{-1}L_k^4,
\end{split}
\end{equation}
\begin{equation}
\begin{split}
\sum_{k=0}^{n}\binom{n}{k}\binom{k+m}{m}^{-1}F_k^3L_k
&=\frac{1}{5}\binom{m+n}{n}^{-1}\Bigl(3^{N}F_{2n-2m}-2(-1)^nF_{n-m}\Bigr)\\
&\quad +\sum_{k=1}^{m}\binom{m}{k}\binom{k+n}{n}^{-1}F_k^3L_k,
\end{split}
\end{equation}
\begin{equation}
\begin{split}
\sum_{k=0}^{n}\binom{n}{k}\binom{k+m}{m}^{-1}F_kL_k^3
&=\binom{m+n}{n}^{-1}\Bigl(3^{N}F_{2n-2m}+2(-1)^nF_{n-m}\Bigr)\\
&\quad +\sum_{k=1}^{m}\binom{m}{k}\binom{k+n}{n}^{-1}F_kL_k^3,
\end{split}
\end{equation}
and
\begin{equation}
\begin{split}
\sum_{k=0}^{n}\binom{n}{k}\binom{k+m}{m}^{-1}F_k^2L_k^2
&=\frac{1}{5}\binom{m+n}{n}^{-1}\Bigl(3^{N}L_{2n-2m}-2^{N+1}\Bigr)\\
&\quad -\sum_{k=1}^{m}\binom{m}{k}\binom{k+n}{n}^{-1}F_k^2L_k^2.
\end{split}
\end{equation}
\end{proposition}
\begin{proof}
Apply Theorem~\ref{thm.general_powers} with $d=4$ and $x=1$. Here $(\lambda_0,\dots,\lambda_4)=(\alpha^4,-\alpha^2,1,-\beta^2,\beta^4)$. Use $1+\alpha^4=3\alpha^2$, $1-\alpha^2=-\alpha$ and their conjugates.
\end{proof}

\begin{proposition}\label{prop.quartic2}
Let $m$ and $n$ be non-negative integers, put $N=m+n$, and let $\delta_N=1$ if $N=0$ and $\delta_N=0$ otherwise. For $r\in\{0,\dots,4\}$ and $j\in\mathbb Z$, define
\[
\Omega_r(j)=\begin{cases}5^{N/2}L_j, & \text{if $N+r$ is even;}\\ 5^{(N+1)/2}F_j, & \text{if $N+r$ is odd.}\end{cases}
\]
Then
\begin{equation}
\begin{split}
\sum_{k=0}^{n}(-1)^k\binom{n}{k}\binom{k+m}{m}^{-1}F_k^4
&=\frac{1}{25}\binom{m+n}{n}^{-1}\Bigl((-1)^n\Omega_4(2n-2m)-4\,\Omega_4(n-m)+6\delta_N\Bigr)\\
&\quad -\sum_{k=1}^{m}(-1)^k\binom{m}{k}\binom{k+n}{n}^{-1}F_k^4,
\end{split}
\end{equation}
\begin{equation}
\begin{split}
\sum_{k=0}^{n}(-1)^k\binom{n}{k}\binom{k+m}{m}^{-1}L_k^4
&=\binom{m+n}{n}^{-1}\Bigl((-1)^n\Omega_0(2n-2m)+4\,\Omega_0(n-m)+6\delta_N\Bigr)\\
&\quad -\sum_{k=1}^{m}(-1)^k\binom{m}{k}\binom{k+n}{n}^{-1}L_k^4,
\end{split}
\end{equation}
\begin{equation}
\begin{split}
\sum_{k=0}^{n}(-1)^k\binom{n}{k}\binom{k+m}{m}^{-1}F_k^3L_k
&=\frac{1}{5\sqrt5}\binom{m+n}{n}^{-1}\Bigl((-1)^n\Omega_3(2n-2m)-2\,\Omega_3(n-m)\Bigr)\\
&\quad +\sum_{k=1}^{m}(-1)^k\binom{m}{k}\binom{k+n}{n}^{-1}F_k^3L_k,
\end{split}
\end{equation}
\begin{equation}
\begin{split}
\sum_{k=0}^{n}(-1)^k\binom{n}{k}\binom{k+m}{m}^{-1}F_kL_k^3
&=\frac{1}{\sqrt5}\binom{m+n}{n}^{-1}\Bigl((-1)^n\Omega_1(2n-2m)+2\,\Omega_1(n-m)\Bigr)\\
&\quad +\sum_{k=1}^{m}(-1)^k\binom{m}{k}\binom{k+n}{n}^{-1}F_kL_k^3,
\end{split}
\end{equation}
and
\begin{equation}
\begin{split}
\sum_{k=0}^{n}(-1)^k\binom{n}{k}\binom{k+m}{m}^{-1}F_k^2L_k^2
&=\frac{1}{5}\binom{m+n}{n}^{-1}\Bigl((-1)^n\Omega_2(2n-2m)-2\delta_N\Bigr)\\
&\quad -\sum_{k=1}^{m}(-1)^k\binom{m}{k}\binom{k+n}{n}^{-1}F_k^2L_k^2.
\end{split}
\end{equation}
\end{proposition}
\begin{proof}
Apply Theorem~\ref{thm.general_powers} with $d=4$ and $x=-1$. Use $1-\alpha^4=-\sqrt5\,\alpha^2$, $1+\alpha^2=\sqrt5\,\alpha$, $1-\beta^4=\sqrt5\,\beta^2$ and $1+\beta^2=-\sqrt5\,\beta$. Using the convention $0^0=1$ from Lemma~\ref{lem.main} when $N=m+n=0$, the middle term with $\lambda_2=1$ contributes $c_2(-1)^m 0^N = c_2\delta_N$ (since $N=0$ forces $m=0$).
\end{proof}

The first two identities in the next corollary are due to Kili\c{c} and Ionascu~\cite{kilic10}.

\begin{corollary}\label{cor.quartic_special}
For any non-negative integer $n$,
\begin{equation*}
\sum_{k=0}^{n}\binom{n}{k}\binom{k+n}{n}^{-1}F_k^4
=\frac{1}{25}\binom{2n}{n}^{-1}\bigl(9^n-4(-1)^n+3\cdot4^n\bigr),
\end{equation*}
\begin{equation*}
\sum_{k=0}^{n}\binom{n}{k}\binom{k+n}{n}^{-1}L_k^4
=\binom{2n}{n}^{-1}\bigl(9^n+4(-1)^n+3\cdot4^n\bigr)+8,
\end{equation*}
\begin{equation*}
\sum_{k=0}^{n}\binom{n}{k}\binom{k+n}{n}^{-1}F_k^2L_k^2
=\frac{1}{5}\binom{2n}{n}^{-1}\bigl(9^n-4^n\bigr).
\end{equation*}
\end{corollary}
\begin{proof}
Set $m=n$ in Proposition~\ref{prop.quartic1}. The correction sum equals the left-hand side minus its $k=0$ term (which is $16$ for $L_k^4$ and $0$ otherwise); solve for the left-hand side.
\end{proof}

\begin{corollary}\label{cor.quartic_special2}
For any non-negative integer $n$,
\begin{equation*}
\sum_{k=0}^{n}(-1)^k\binom{n}{k}\binom{k+n}{n}^{-1}F_k^4
=\frac{1}{25}\binom{2n}{n}^{-1}\bigl(5^n((-1)^n-4)+3\delta_n\bigr),
\end{equation*}
\begin{equation*}
\sum_{k=0}^{n}(-1)^k\binom{n}{k}\binom{k+n}{n}^{-1}L_k^4
=\binom{2n}{n}^{-1}\bigl(5^n((-1)^n+4)+3\delta_n\bigr)+8,
\end{equation*}
\begin{equation*}
\sum_{k=0}^{n}(-1)^k\binom{n}{k}\binom{k+n}{n}^{-1}F_k^2L_k^2
=\frac{1}{5}\binom{2n}{n}^{-1}\bigl((-5)^n-\delta_n\bigr),
\end{equation*}
\end{corollary}
\begin{proof}
Here $\delta_0=1$ and $\delta_n=0$ for $n\ge1$. Set $m=n$ in Proposition~\ref{prop.quartic2} and argue as for Corollary~\ref{cor.quartic_special}, noting that $\Omega_r(0)=2\cdot5^n$ for even $r$.
\end{proof}

\begin{remark}
No diagonal ($m=n$) evaluation of the full sums with summand $F_k^3L_k$ or $F_kL_k^3$ follows from this method. In these cases the correction sum cancels the left-hand side and the identity reduces to $0=0$.
\end{remark}

\section{Binomial Transforms}

The polynomial structure of Lemma~\ref{lem.main} in which every power of $x$ on both sides is non-negative invites a ratio-weighted analogue of the classical binomial transform.

Two sequences of complex numbers $(s_k)$ and $(\sigma_k)$, $k=0,1,2,\ldots$, are called a binomial-transform pair if
\begin{equation}\label{bt}
s_n  = \sum_{k = 0}^n {( - 1)^k \binom{{n}}{k}\sigma _k },
\end{equation}
for every non-negative integer $n$. It is known that~\eqref{bt} holds if and only if
\begin{equation*}
\sigma_n  = \sum_{k = 0}^n {( - 1)^k \binom{{n}}{k}s_k } .
\end{equation*}

\begin{lemma}\label{qqdca04}
Let $\left\{(a_k),(b_k)\right\}$, $k=0,1,2,\ldots$, be a binomial-transform pair. Define a linear functional $\mathcal{L}$ on the polynomial ring by $\mathcal{L}(x^k)=a_k$ for every non-negative integer $k$. Then $\mathcal{L}((1-x)^n)=b_n$ for every non-negative integer $n$.
\end{lemma}
\begin{proof}
Expanding $(1-x)^n$ by the binomial theorem and applying the linearity of $\mathcal{L}$ gives
\[
\mathcal{L}\big((1-x)^n\big) = \sum_{k=0}^n (-1)^k \binom{n}{k} \mathcal{L}(x^k) = \sum_{k=0}^n (-1)^k \binom{n}{k} a_k = b_n,
\]
where the last equality follows from the inverse binomial-transform relation~\eqref{bt}.
\end{proof}

The following identity is known. It is the case of a zero outer parameter in Chen's theorem~\cite{chen07}, in the form given in~\cite[Equation~(12.2)]{adegoke25}; see also~\cite{gouldq14}. We include a short proof for completeness.

\begin{theorem}[Transform identity]\label{thm.master_transform}
Let $\left\{(a_k),(b_k)\right\}$ be a binomial-transform pair. Let $m,n\ge 0$ be integers, and let $\mathcal{L}$ be a linear functional on $\mathbb C[x]$ with $\mathcal{L}(x^k)=a_k$ for $k\ge 0$. Then
\begin{equation}\label{eq.master_transform}
\sum_{k=0}^{n} (-1)^k\binom{n}{k}\binom{k+m}{m}^{-1} a_{m+k}
= (-1)^m\binom{n+m}{m}^{-1}b_{m+n} - \sum_{k=1}^{m} (-1)^k\binom{m}{k}\binom{k+n}{n}^{-1} a_{m-k}.
\end{equation}
\end{theorem}

\begin{proof}
Replace $x$ by $-x$ in~\eqref{main}:
\begin{multline*}
\sum_{k=0}^{n} \binom{n}{k}\binom{k+m}{m}^{-1} (-1)^{m+k}x^{m+k}\\
= \binom{n+m}{m}^{-1}(1-x)^{m+n} - \sum_{k=1}^{m} \binom{m}{k}\binom{k+n}{n}^{-1} (-1)^{m-k}x^{m-k}.
\end{multline*}
Apply $\mathcal{L}$ to both sides, using $\mathcal{L}(x^j)=a_j$ and Lemma~\ref{qqdca04}, and then multiply through by $(-1)^m$.
\end{proof}

\begin{remark}
Let $r\in\mathbb C$. Applying Theorem~\ref{thm.master_transform} to the sequence $(r^ka_k)$ gives
\begin{align}\label{eq.twisted_transform}
&\sum_{k=0}^{n}(-1)^k\binom{n}{k}\binom{k+m}{m}^{-1}r^{m+k}a_{m+k}\nonumber\\
&\qquad= (-1)^m\binom{n+m}{m}^{-1}\tilde{b}_{m+n}(r)
- \sum_{k=1}^{m}(-1)^k\binom{m}{k}\binom{k+n}{n}^{-1}r^{m-k}a_{m-k},
\end{align}
where $\tilde{b}_j(r)=\sum_{k=0}^{j}(-1)^k\binom{j}{k}r^ka_k$.
\end{remark}

\subsection{Bernoulli-Number Identities}

Define a linear functional by $\mathcal{L}_B(x^k) = (-1)^kB_k$ (with the convention $B_0=1$, $B_1=-1/2$, $B_2=1/6$, and $B_{2j+1}=0$ for $j\ge 1$). The recurrence $\sum_{k=0}^{r}\binom{r}{k}B_k = (-1)^rB_r$ ($r\ge 0$) shows that the sequence $a_k=(-1)^kB_k$ is its own binomial transform:
\[
b_r = \mathcal{L}_B\big((1-x)^r\big) = \sum_{k=0}^{r}(-1)^k\binom{r}{k}(-1)^k B_k = \sum_{k=0}^{r}\binom{r}{k}B_k = (-1)^rB_r = a_r .
\]
Substituting $a_j = b_j = (-1)^j B_j$ into Theorem~\ref{thm.master_transform} and multiplying through by $(-1)^m$ yields, for all non-negative integers $m$ and $n$, the shifted Bernoulli ratio sum
\begin{equation}\label{eq.bernoulli_ratio}
\sum_{k=0}^{n}\binom{n}{k}\binom{k+m}{m}^{-1} B_{m+k}
= (-1)^{m+n}\binom{n+m}{m}^{-1} B_{m+n} - \sum_{k=1}^{m}\binom{m}{k}\binom{k+n}{n}^{-1} B_{m-k}.
\end{equation}
When $m+n\ge 2$, the factor $(-1)^{m+n}$ may be omitted, since $B_{m+n}=0$ for odd $m+n\ge 3$.

\begin{example}[Specializations of~\eqref{eq.bernoulli_ratio}]
We record two concrete families obtained by fixing $m$:
\begin{enumerate}
\item Setting $m=1$ in~\eqref{eq.bernoulli_ratio} gives, for every integer $n\ge 1$,
\[
\sum_{k=0}^{n}\binom{n}{k}\frac{B_{k+1}}{k+1} = \frac{B_{n+1} - 1}{n+1}.
\]
In particular, when $n\ge 2$ is even (so that $n+1$ is odd and $B_{n+1}=0$), we obtain
\[
\sum_{k=0}^{n}\binom{n}{k}\frac{B_{k+1}}{k+1} = -\frac{1}{n+1}.
\]

\item Setting $m=2$ in~\eqref{eq.bernoulli_ratio} gives, for every integer $n\ge 0$,
\[
\sum_{k=0}^{n}\binom{n}{k}\frac{2B_{k+2}}{(k+1)(k+2)}
= \frac{2B_{n+2}}{(n+1)(n+2)} + \frac{1}{n+1} - \frac{2}{(n+1)(n+2)}
= \frac{2B_{n+2} + n}{(n+1)(n+2)}.
\]
When $n\ge 1$ is odd (so that $B_{n+2}=0$), this simplifies cleanly to
\[
\sum_{k=0}^{n}\binom{n}{k}\frac{2B_{k+2}}{(k+1)(k+2)} = \frac{n}{(n+1)(n+2)}.
\]
\end{enumerate}
\end{example}

\subsection{Catalan-Number Identities}
Let $C_k=\binom{2k}k/(k+1)$ be the $k$th Catalan number. The following identity is equivalent, by binomial inversion, to Touchard's identity~\cite{touchard28}; see also~\cite{sulei23}:
\begin{equation}\label{pn5otn6}
\sum_{k = 0}^n {( - 1)^k \binom{{n}}{k}2^{ - k} C_{k + 1} } 
=\begin{cases}
 2^{ - n} C_{n/2},&\text{if $n$ is even;}  \\ 
 0,&\text{if $n$ is odd;} \\ 
 \end{cases}
\end{equation}
which holds for every non-negative integer $n$. Hence we have the binomial-transform pair
\begin{equation*}
a_k=2^{ - k} C_{k + 1},\quad b_k=\begin{cases}
 2^{ - k} C_{k/2},&\text{if $k$ is even;}  \\ 
 0,&\text{if $k$ is odd.} \\ 
 \end{cases}
\end{equation*}
Using this in Theorem~\ref{thm.master_transform} we find that if $m$ and $n$ are non-negative integers having opposite parity, then
\begin{equation*}
\sum_{k = 0}^n {( - 1)^k \binom{{n}}{k}\binom{{k + m}}{m}^{ - 1} 2^{ - k} C_{m + k + 1} }  = \sum_{k = 1}^m {( - 1)^{k - 1} \binom{{m}}{k}\binom{{k + n}}{n}^{ - 1} 2^k C_{m - k + 1} } .
\end{equation*}

\begin{example}[Same-parity and $m=1$ Catalan specializations]
When $m$ and $n$ are non-negative integers having the \emph{same} parity (so that $m+n$ is even), Theorem~\ref{thm.master_transform} applied to~\eqref{pn5otn6} gives
\begin{align*}
&\sum_{k = 0}^n (-1)^k \binom{n}{k}\binom{k + m}{m}^{-1} 2^{-k} C_{m + k + 1}\\
&\qquad = (-1)^m \binom{n+m}{m}^{-1} 2^{-n} C_{(m+n)/2}
+ \sum_{k = 1}^m (-1)^{k - 1} \binom{m}{k}\binom{k + n}{n}^{-1} 2^k C_{m - k + 1}.
\end{align*}
Setting $m=1$ in the opposite-parity and same-parity formulas yields
\[
\sum_{k=0}^{n} (-1)^k \binom{n}{k}\frac{2^{-k} C_{k+2}}{k+1}
= \begin{cases}
\dfrac{2}{n+1}, & \text{if $n$ is even;}\\[10pt]
\dfrac{2 - 2^{-n} C_{(n+1)/2}}{n+1}, & \text{if $n$ is odd.}
\end{cases}
\]
\end{example}

\subsection{Fibonacci and Lucas Binomial-Transform Examples}

The classical identities obtained under Proposition~\ref{prop.one},
\begin{equation}\label{eq.bt_fib_luc}
\sum_{k=0}^{n} (-1)^k \binom{n}{k} F_k = -F_n, \qquad
\sum_{k=0}^{n} (-1)^k \binom{n}{k} L_k = L_n,
\end{equation}
immediately furnish two binomial-transform pairs:
\[
(a_k, b_k) = (F_k, -F_k) \qquad \text{and} \qquad (a_k, b_k) = (L_k, L_k).
\]

\begin{example}[Applying Theorem~\ref{thm.master_transform} to~\eqref{eq.bt_fib_luc}]
Substituting $(a_k, b_k) = (F_k, -F_k)$ and $(L_k, L_k)$ into~\eqref{eq.master_transform} gives, for all non-negative integers $m$ and $n$,
\[
\sum_{k=0}^{n} (-1)^k \binom{n}{k}\binom{k+m}{m}^{-1} F_{m+k}
= (-1)^{m+1} \binom{n+m}{m}^{-1} F_{m+n}
- \sum_{k=1}^{m} (-1)^k \binom{m}{k}\binom{k+n}{n}^{-1} F_{m-k}
\]
and
\[
\sum_{k=0}^{n} (-1)^k \binom{n}{k}\binom{k+m}{m}^{-1} L_{m+k}
= (-1)^{m} \binom{n+m}{m}^{-1} L_{m+n}
- \sum_{k=1}^{m} (-1)^k \binom{m}{k}\binom{k+n}{n}^{-1} L_{m-k}.
\]
In particular, setting $m=1$ (and noting $F_0=0$, $L_0=2$) yields
\[
\sum_{k=0}^{n} (-1)^k \binom{n}{k}\frac{F_{k+1}}{k+1} = \frac{F_{n+1}}{n+1}, \qquad
\sum_{k=0}^{n} (-1)^k \binom{n}{k}\frac{L_{k+1}}{k+1} = \frac{2 - L_{n+1}}{n+1}.
\]
\end{example}

The following identities were derived in~\cite[Theorem 3.2]{adegoke21} for $s$ any integer:
\begin{equation}\label{quzrd1w}
\sum_{k = 0}^n (-1)^k \binom{n}{k}F_{k + s}^3 = \frac{1}{5}\left( (-1)^n 2^n F_{n + 3s} - (-1)^s 3F_{2n + s} \right)
\end{equation}
and
\begin{equation}\label{rg3h90d}
\sum_{k = 0}^n (-1)^k \binom{n}{k}L_{k + s}^3 = (-1)^n 2^n L_{n + 3s} + (-1)^s 3L_{2n + s}.
\end{equation}
Identities~\eqref{quzrd1w} and~\eqref{rg3h90d} provide two binomial-transform pairs
\begin{align}\label{x9b30fw}
(a_k,b_k)&=\left( F_{k + s}^3 , \frac{1}{5}\left( (-1)^k 2^k F_{k + 3s} - (-1)^s 3F_{2k + s} \right) \right)\text{ and }\nonumber\\
(a_k,b_k)&=\left( L_{k + s}^3 , (-1)^k 2^k L_{k + 3s} + (-1)^s 3L_{2k + s} \right).
\end{align}

\begin{example}
Theorem~\ref{thm.master_transform} applied to~\eqref{quzrd1w} and~\eqref{rg3h90d} using~\eqref{x9b30fw} gives
\begin{align}
\sum_{k=0}^{n} (-1)^k \binom{n}{k}\binom{k+m}{m}^{-1} F_{m+s+k}^3
&= \frac{1}{5}\binom{n+m}{m}^{-1}\left((-1)^n 2^{m+n} F_{m+n+3s} - (-1)^{m+s} 3F_{2m+2n+s}\right) \nonumber \\
&\quad - \sum_{k=1}^{m} (-1)^k \binom{m}{k}\binom{k+n}{n}^{-1} F_{m+s-k}^3
\end{align}
and
\begin{align}
\sum_{k=0}^{n} (-1)^k \binom{n}{k}\binom{k+m}{m}^{-1} L_{m+s+k}^3
&= \binom{n+m}{m}^{-1}\left((-1)^n 2^{m+n} L_{m+n+3s} + (-1)^{m+s} 3L_{2m+2n+s}\right) \nonumber \\
&\quad - \sum_{k=1}^{m} (-1)^k \binom{m}{k}\binom{k+n}{n}^{-1} L_{m+s-k}^3.
\end{align}
\end{example}

\section{Concluding Comments}
In this paper, we have used the elementary split-binomial identity in Lemma~\ref{lem.main} as a unified engine to derive linear, quadratic, cubic, and quartic Fibonacci--Lucas sums weighted by the binomial ratio $\binom{n}{k}\binom{k+m}{m}^{-1}$, together with a ratio-weighted binomial transform framework for Bernoulli, Catalan, and related sequences.

More generally, consider the Lucas sequences of the first and second kinds, $U_j(p,q)$ and $V_j(p,q)$~\cite{horadam65}, defined for $p,q\in\mathbb C$ ($q\ne 0$, $\Delta = p^2 - 4q \ne 0$) by
\[
U_j = pU_{j-1} - qU_{j-2} \quad (U_0=0,\; U_1=1), \qquad
V_j = pV_{j-1} - qV_{j-2} \quad (V_0=2,\; V_1=p),
\]
with distinct characteristic roots $\rho, \sigma$ satisfying $\rho+\sigma=p$, $\rho\sigma=q$, and $\rho-\sigma=\sqrt{\Delta}$, so that $U_j = (\rho^j - \sigma^j)/\sqrt{\Delta}$ and $V_j = \rho^j + \sigma^j$.

The same argument used in deriving~\eqref{eq.general_powers} applies to the Lucas sequences. Let $x\ne0$ and put $\lambda_t=\rho^{d-t}\sigma^{t}$. Then
\begin{align}
\sum_{k=0}^{n}\binom{n}{k}\binom{k+m}{m}^{-1}U_k^rV_k^sx^k
&=\frac{x^{-m}}{\Delta^{r/2}}\binom{m+n}{n}^{-1}\sum_{t=0}^{d}c_t\lambda_t^{-m}(1+\lambda_tx)^{m+n}\nonumber\\
&\qquad-(-1)^r\sum_{k=1}^{m}q^{-dk}\binom{m}{k}\binom{k+n}{n}^{-1}U_k^rV_k^sx^{-k}.\label{UV_master}
\end{align}
Indeed, $\lambda_t^{-1}=q^{-d}\lambda_{d-t}$ and $c_{d-t}=(-1)^rc_t$. Here the same square root $\sqrt{\Delta}=\rho-\sigma$ is used in $\Delta^{r/2}$.

\begin{remark}
Specializing $(p,q)$ in~\eqref{UV_master} directly recovers:
\begin{itemize}
\item $(p,q)=(1,-1)$: the Fibonacci and Lucas master identity (Theorem~\ref{thm.general_powers});
\item $(p,q)=(2,-1)$: the corresponding ratio-weighted sums for the Pell numbers $P_k = U_k(2,-1)$ and Pell--Lucas numbers $Q_k = V_k(2,-1)$ (with $\Delta = 8$);
\item $(p,q)=(1,-2)$: the corresponding ratio-weighted sums for the Jacobsthal numbers $J_k = U_k(1,-2)$ and Jacobsthal--Lucas numbers $j_k = V_k(1,-2)$ (with $\Delta = 9$).
\end{itemize}
\end{remark}

\end{document}